\documentclass[11pt,reqno]{amsart}
\usepackage{amssymb,microtype}
\usepackage[hidelinks]{hyperref}
\hypersetup{pdftitle={The Steiner ratio of the Euclidean plane},
  pdfauthor={Ilia Bardamov},pdflang={en},
  pdfkeywords={Steiner ratio, Gilbert-Pollak conjecture, Steiner minimal tree, minimum spanning tree}}

\newtheorem{theorem}{Theorem}[section]
\newtheorem{proposition}[theorem]{Proposition}
\newtheorem{lemma}[theorem]{Lemma}
\newtheorem{corollary}[theorem]{Corollary}
\numberwithin{equation}{section}
\newcommand{\R}{\mathbb R}
\newcommand{\ip}[2]{\langle #1,#2\rangle}
\newcommand{\diam}{\operatorname{diam}}
\newcommand{\HH}{\mathcal H}

\title[The Steiner ratio of the Euclidean plane]
      {The Steiner ratio of the Euclidean plane}
\author{Ilia Bardamov}
\address{\textnormal{Ilia Bardamov}, Lomonosov Moscow State University, Russia.}
\email{bardamoff5125@gmail.com}
\date{}

\begin{document}
\begin{abstract}
We prove the Gilbert--Pollak conjecture. For every finite set of at
least two points in the Euclidean plane, the length of a Steiner
minimal tree is at least $\sqrt{3}/2$ times the length of a minimum
spanning tree. We prove a stronger inequality for points marked on the
union of all minimum spanning trees of a second set. In an extremal
counterexample all vertices of this union lie on the boundary of one
face. A two-sided variation then forces the vertices onto a triangular
lattice. We formalize both inequalities and sharpness in Lean~4.
\end{abstract}
\maketitle

\section{Introduction}

For a nonempty finite set $P\subset\R^2$, let $M(P)$ be the minimum
length of a tree with vertex set $P$. Let $S(P)$ be the infimum of
the lengths of trees whose vertex sets contain $P$. All trees are
finite. Edges are straight segments, and length is the sum of their
Euclidean lengths. Edges are adjacent only at common endpoints. We
recall in Section~\ref{sec:face} why the infimum is attained. Both
lengths vanish for a singleton. Otherwise
$M(P)\ge S(P)\ge\diam P>0$, by considering the path between two
farthest points. The \emph{Steiner ratio} of the plane is the infimum
of $S(P)/M(P)$ over all such $P$ with at least two points.

For the vertices of a unit equilateral triangle, $M(P)=2$ and the
three segments to the center have total length $\sqrt{3}$. Gilbert and
Pollak \cite{gp} conjectured that this triangle gives the least possible
ratio. Ivanov and Tuzhilin \cite{it} discuss the gap in the proposed
proof of Du and Hwang \cite{dh}. Computer-assisted lower bounds
of $0.8559$ and $0.8564$ are reported by Ke et al.~\cite{ke} and
Tomar \cite[Theorem~1.1]{tomar}, respectively.

\begin{theorem}\label{thm:main}
For every finite set $P\subset\R^2$ with $|P|\ge2$,
\[
 S(P)\ge\frac{\sqrt{3}}{2}M(P).
\]
The Steiner ratio of the plane is $\sqrt{3}/2$.
\end{theorem}

Let $H(P)$ be the union of all minimum spanning trees on $P$.
De Wet \cite[Chapter~6, Lemmas 6.6 and 6.9]{thesis} studied the
rigidity of this graph. We separate $P$ from the set $X$ to be
connected, allowing the points of $X$ to lie anywhere on $H(P)$.
We can then cut a Steiner tree for $X$ where it meets an edge of
$H(P)$ and keep the point of intersection as a mark in both parts.

Section~\ref{sec:marks} gives the inequality for marked points.
Sections~\ref{sec:maximum} and~\ref{sec:face} show that in an extremal
counterexample $H(P)$ has at most $2|P|-3$ edges.
If these edges have $c$ distinct lengths, the two-sided variation in
Section~\ref{sec:motion} gives at least $2|P|-4+c$ edges.
Equality in both bounds puts $P$, after scaling, on a unit triangular
lattice.
For lattice vertices connected by unit steps, de Wet
\cite[Theorem~1]{lattice} proved the desired inequality using the
reciprocal convention for the ratio. In Section~\ref{sec:grid} we
give a proof in barycentric coordinates that covers marks in the
interiors of edges as well.

The proof presented here and its Lean formalization were obtained
independently and completed on 12 December 2026. The author subsequently
learned of related work by Jialin He~\cite{he} and the Gilbert--Pollak
formal proof project~\cite{formal}. For $|P|\ge2$, give $P$ its
bottleneck ultrametric and keep the sites in their original positions.
At each height $0\le t\le D(P)$ the paths in \cite[(3)]{he} meet
exactly the $n_X(t)$ components counted in Section~\ref{sec:marks}.
Thus the cost $\Phi(X)$ in \cite[(4)]{he} equals $G_P(X)$
by \eqref{eq:gain}. Both \cite[Lemma~3.4]{he} and \cite[Lemma~9.4]{formal}
reduce the problem to three sites. In Sections~\ref{sec:motion}
and~\ref{sec:grid} we use a common minimum spanning tree for both signs
of the variation and reduce the problem to the triangular lattice.

\subsection*{Use of AI}
OpenAI's Codex found the proof after exploratory work with ChatGPT.
Codex also formalized the proof in Lean and was used to draft and
check the manuscript.

\section{A spanning tree problem with marked points}\label{sec:marks}

Put $\sigma=\sqrt{3}/2$. For a finite connected graph $K$ with
nonnegative edge weights let $W(K)$ be the minimum weight of a
spanning tree. At level $t\ge0$ keep all vertices and the edges of
weight at most $t$. Write $k_K(t)$ for the number of components. If
$A$ is a minimum spanning tree, then $A$ and $K$ have the same
components at every level. Indeed, if an edge of weight at most $t$
joined two components of the forest in $A$, it could replace a
heavier edge on the path in $A$ between its ends. Thus $A$ has
$k_K(t)-1$ edges heavier than $t$, and
\begin{equation}\label{eq:levels}
 W(K)=\int_0^\infty (k_K(t)-1)\,dt.
\end{equation}
Kruskal's algorithm scans the edges in order of nondecreasing weight,
adding each edge whose ends are still in different components. The
result has the required components at every level and is therefore
minimal by \eqref{eq:levels}. In particular, an edge belongs to some
minimum spanning tree if and only if no path of strictly lighter
edges joins its ends. For sufficiency put it first among edges of
the same weight. Equivalently, the edge has minimum weight across
some cut. Indeed, take the component of one end formed by strictly
lighter edges. Conversely, any path between the ends must cross
the cut.

From now on $K$ is the complete graph on $P$, with Euclidean weights.
Call an edge satisfying this criterion \emph{eligible}. The eligible
edges and the vertices of $P$ form $H=H(P)$. Write $D(P)$ for the
first level at which $K$ is connected. For a singleton $D(P)=0$.
Otherwise $D(P)$ is the largest edge length in every minimum
spanning tree.

The graph $H$ is plane. For an eligible edge $pq$, no third vertex
has distance less than $|p-q|$ from both ends. In particular the open
segment contains no vertex, which also excludes collinear overlaps.
Two edges crossing in their interiors would be diagonals of a convex
quadrilateral. At a vertex with angle at least $90^\circ$, both
incident sides are shorter than the diagonal joining their other ends,
contrary to eligibility.

Let $X$ be a nonempty finite set of \emph{marks} on $H$. Add one new
vertex $o$ to $K$. Each mark $x$ gives the following edges, called
\emph{links}, incident with $o$.
\begin{enumerate}
\item If $x=p\in P$, add $op$ of weight zero.
\item If $x$ lies in the interior of $pq\in H$, add $op$ and $oq$ of
weights $|x-p|$ and $|x-q|$, respectively.
\end{enumerate}
Parallel links are allowed. Write $B_X$ for all the links and put
\[
 G_P(X)=W(K)-W(K+B_X).
\]
For $X=P$ the links form a spanning tree of weight zero, so
$G_P(P)=M(P)$. We shall prove the following strengthening of
Theorem~\ref{thm:main}.

\begin{theorem}\label{thm:marked}
If $P$ is a nonempty finite subset of the plane and $X$ is a nonempty
finite subset of $H(P)$, then
\[
 S(X)\ge \sigma G_P(X).
\]
\end{theorem}

For example, take the vertices of a unit equilateral triangle as $P$
and let $X$ consist of one vertex and the midpoint of the opposite
side. The three links have weights $0,1/2,1/2$. Thus $G_P(X)=2-1=1$,
whereas $S(X)=M(X)=\sigma$. The marked inequality is sharp even for
two marks, and $G_P(X)$ can exceed $M(X)$.

Let $n_X(t)$ count the components of $K$ at level $t$ reached by links
of weight at most $t$. There are $k_K(t)+1-n_X(t)$ components after
adjoining $o$ and the links, also when $o$ is isolated. Thus
\begin{equation}\label{eq:gain}
 G_P(X)=\int_0^\infty(n_X(t)-1)\,dt .
\end{equation}

\begin{lemma}\label{lem:gain}
For fixed $P$, $G=G_P$ is nondecreasing under inclusion, vanishes on
singletons and satisfies
\begin{equation}\label{eq:union}
 G(X\cup Y)\le G(X)+G(Y)\qquad (X\cap Y\ne\varnothing).
\end{equation}
Deleting a vertex of $P$ incident with no link preserves the
admissibility of $X$ and cannot decrease $G_P(X)$.
\end{lemma}

\begin{proof}
Monotonicity follows from \eqref{eq:gain}. For a mark at a vertex,
$n_{\{x\}}(t)=1$ for all $t\ge0$. For a mark inside an edge of length
$a$, its ends are in different components below level $a$. If the
link weights are $s,a-s$, then
\[
 \int_0^a n_{\{x\}}(t)\,dt=(a-s)+s=a.
\]
From level $a$ on the count is one. This proves the singleton assertion,
hence also $G\ge0$. Counting the components reached by the two sets of
links gives
$n_{X\cup Y}+n_{X\cap Y}\le n_X+n_Y$ at each level. Integration gives
\eqref{eq:union}.

Deleting a vertex with no link leaves both ends of every edge
carrying an interior mark. No path of strictly shorter edges can be
created by deletion. Each component reached by a link still contains
the corresponding endpoint, and distinct components cannot merge.
Now apply \eqref{eq:gain}.
\end{proof}

\section{An extremal configuration}\label{sec:maximum}

Suppose that Theorem~\ref{thm:marked} fails. Among counterexamples
choose the least number $m$ of marks and then the least number $N$ of
vertices of $P$. By Lemma~\ref{lem:gain}, $m\ge2$, so $N\ge2$.
For $N=2$ identify the segment with $[0,d]$ and let $u,v$ be the
least and greatest coordinates of the marks. Below level $d$ the two
ends are reached from levels $u$ and $d-v$, respectively. Thus
\eqref{eq:gain} gives $G_P(X)=(d-u)+v-d=v-u=S(X)$. Hence $N\ge3$.

Choose $\gamma>1/\sigma$ so that $G_P(X)>\gamma S(X)$ for some
counterexample of these sizes. Label the vertices $p_1,\ldots,p_N$
and the marks $x_1,\ldots,x_m$. Normalize by $p_1=0$ and $D(P)=1$.
Over all normalized configurations of these sizes, allowing coincident
labels, put
\begin{equation}\label{eq:max}
 \varepsilon=\max\bigl(G_P(X)-\gamma S(X)\bigr).
\end{equation}
Among maximizers choose one maximizing
\begin{equation}\label{eq:Q}
 Q=\sum_{i=1}^N |p_i|^2+\sum_{j=1}^m |x_j|^2 .
\end{equation}

\begin{lemma}\label{lem:max}
Both maxima exist. In the chosen configuration the $N$ vertices are
distinct and the $m$ marks are distinct. Every vertex of $P$ is incident
with a link of weight strictly less than one. Moreover,
$0<\varepsilon<1$.
\end{lemma}

\begin{proof}
Paths in a minimum spanning tree give $|p_i|\le N-1$. The function
$D$ is continuous since it is the minimum, over spanning trees, of
the largest edge length. Work on the complete graph on the $N$
labels. For each mark choose either a vertex label or two distinct
labels $p,q$ and write $x=(1-s)p+sq$ with $0\le s\le1$ in the
second case. Requiring $pq$ to belong to some minimum spanning tree
is a closed condition, a finite union of equalities between continuous
functions. Different marks may use different trees. These finitely
many choices give a finite union of compact parameter spaces.

On each space keep both links for an edge mark, even at $s=0,1$.
Both spanning tree weights are continuous as minima of finitely many
continuous functions. At $x=p$ the extra link $oq$ of weight $|p-q|$
duplicates the path $o,p,q$ at every level at which it is present.
Thus it does not affect the weight. Coincident vertex labels are
joined at every level by zero edges. Contracting them preserves the
component counts, hence both weights. It also preserves eligibility
for edges of positive length. Paths of strictly shorter edges project
to walks in the quotient, and such walks lift by inserting zero
edges between coincident labels. A mark on a contracted edge gives
two links of weight zero. After contraction and removal of redundant
endpoint links, repeated marks only duplicate links. Indeed, a mark
outside the vertex set lies in the interior of a unique edge by
planarity of $H$. Finally,
\[
 |S(X)-S(X')|\le\sum_{j=1}^m |x_j-x'_j|
\]
by adjoining the segments between corresponding marks in either
direction. This proves attainment.

The maximum in \eqref{eq:max} is positive by scaling our original
counterexample. A coincidence among vertices or among marks would
therefore give a smaller counterexample after contraction or deletion.
Discard all redundant endpoint links now. By Lemma~\ref{lem:gain}
and minimality of $N$, every vertex has a remaining link. Each such
link has weight zero or weight strictly less than the length of its
eligible edge, which is at most one.

Take $x\in X$ and $Y=X\setminus\{x\}$. At every level we have
$n_X-n_Y\le n_{\{x\}}$. From level one on, all three counts equal
one. By \eqref{eq:gain},
\[
 G_P(X)-G_P(Y)\le\int_0^1 n_{\{x\}}(t)\,dt=1+G_P(\{x\})=1.
\]
Minimality of $m$ gives $G_P(Y)\le S(Y)/\sigma\le S(X)/\sigma$.
Since $S(X)>0$, we obtain
$\varepsilon\le1-(\gamma-1/\sigma)S(X)<1$.
\end{proof}

By translation and scaling, for every admissible pair of these sizes
we have
\begin{equation}\label{eq:bound}
 G_P(X)-\varepsilon D(P)\le\gamma S(X).
\end{equation}
The bound imposes no further restriction on the number of marks
in edge interiors.
We fix the chosen maximizer for the rest of the proof. At this pair
\eqref{eq:bound} is an equality.

\section{The Steiner tree and a common face}\label{sec:face}

We first recall why a shortest tree for $X$ exists. Any finite
connected union of segments containing $X$ gives an upper bound on
$S(X)$ by the sum of their lengths. Subdivide at marks, crossings
and endpoints of overlaps, identify coincident vertices, discard
loops and duplicate edges, and take a spanning tree.

Pruning unmarked leaves and suppressing unmarked vertices of degree
two never increases length. By the degree sum formula at most $m-2$
unmarked vertices remain. For each of the finitely many resulting
tree types, place the unmarked vertices in the convex hull of $X$,
since projection onto the hull does not increase distances. Allowing
coincident positions gives a compact domain. A minimizing drawing
therefore exists, and the preceding construction gives a shortest
tree $T$. Prune and suppress again if necessary.

The tree $T$ is embedded. Otherwise two distinct points of the
abstract tree have the same image. Subdivide at those points and
identify them. The path between them becomes a cycle, possibly with
two parallel edges, from which a positive length edge can be removed.
All angles between incident edges are at least $120^\circ$. Indeed,
for two edges making an angle $\theta<120^\circ$, move their common
end a distance $s$ along the angle bisector, leaving the other edges
in place, and join it to the old end by a new edge. The right
derivative of total length at zero is $1-2\cos(\theta/2)<0$. Each
unmarked vertex therefore has degree three and angles $120^\circ$.

\begin{lemma}\label{lem:leaves}
The leaves of $T$ are exactly the marks. The velocities of the marks
which extend to velocities of all vertices of $T$ preserving the
directions of its edges form a subspace of codimension at most one.
\end{lemma}

\begin{proof}
If a mark were not a leaf, split the branches there into two nonempty
groups, keeping the mark in both parts. Each branch contains a leaf,
so both mark sets $X_1,X_2$ have fewer than $m$ elements. Thus
\[
 S(X)\ge S(X_1)+S(X_2)
 \ge\sigma\bigl(G_P(X_1)+G_P(X_2)\bigr)\ge\sigma G_P(X)
\]
by \eqref{eq:union}, a contradiction.

There are now $m-2$ unmarked vertices and $2m-3$ edges. With each
vertex $z$ moving as $z+tv_z$, impose on each edge $ab$ the one linear
condition that $v_b-v_a$ be parallel to $b-a$. The solution space has
dimension at least
\[
 2m+2(m-2)-(2m-3)=2m-1.
\]
Projection to the leaf velocities is injective. Indeed, if all leaves
are fixed and $m>2$, some vertex has two leaf neighbors since there
are more leaves than unmarked vertices. Its velocity is parallel to
two nonparallel directions, hence zero. Removing the two leaves
makes this vertex a fixed leaf. Continue until one edge remains.
\end{proof}

For any such velocities, every edge vector is multiplied by a factor
$1+t\alpha$ which stays positive for small $|t|$. The length $L(t)$
of the moving tree is therefore affine near zero. Write $X_t$ for the
set of positions of the marks at time $t$. We shall use only
$S(X_t)\le L(t)$ and $S(X)=L(0)$.

\begin{lemma}\label{lem:one}
At most one mark lies outside $P$.
\end{lemma}

\begin{proof}
If two marks lie in open edges, let them move along their respective
edges, keeping $P$ and the other marks fixed. Even on the same edge
they have two independent scalar velocities. Lemma~\ref{lem:leaves}
leaves a nonzero choice preserving the directions in $T$.
For small $|t|$ the link weights are affine. Thus $G_P(X_t)$ is convex,
being a constant minus a minimum of affine functions. By
\eqref{eq:bound},
\[
 G_P(X_t)\le\gamma S(X_t)+\varepsilon\le\gamma L(t)+\varepsilon
\]
with equality at zero. The average at $t$ and $-t$ forces equality
throughout. Both configurations maximize \eqref{eq:max}, but
$Q(t)+Q(-t)>2Q(0)$ for $t\ne0$. This contradicts the choice
in \eqref{eq:Q}.
\end{proof}

\begin{proposition}\label{prop:face}
All vertices of $H$ are incident with a common face $F$. In particular,
if $h$ is the number of edges of $H$, then
\begin{equation}\label{eq:upper}
 h\le 2N-3.
\end{equation}
\end{proposition}

\begin{proof}
For $m=2$, Lemmas~\ref{lem:max} and~\ref{lem:one} give $N\le3$
by counting link endpoints. Since $N\ge3$, the graph is a path
on three vertices or a triangle, and the assertion follows.

Suppose $m\ge3$. If $z\in (T\setminus X)\cap H$, cut $T$ at $z$
into two parts, each containing at least one leaf. At a vertex of
degree three group two of the branches together. Adjoin $z$ to both
sets of leaves. The resulting mark sets $X_1,X_2$ have sizes $r+1$
and $m-r+1$ for some $1\le r<m$. Both sizes are at most $m$, and
after relabeling $|X_1|<m$. Since $S(X_1)>0$,
\[
 G_P(X_1)\le S(X_1)/\sigma<\gamma S(X_1).
\]
For $X_2$ we have $G_P(X_2)\le\gamma S(X_2)+\varepsilon$ by
minimality of $m$ or by \eqref{eq:bound} on the same $P$.
The two subtrees span $X_1$ and $X_2$ and their lengths sum to
$S(X)$, so $S(X_1)+S(X_2)\le S(X)$. Monotonicity and \eqref{eq:union}
give
\[
 \begin{aligned}
 G_P(X)&\le G_P(X_1)+G_P(X_2)\\
       &<\gamma\bigl(S(X_1)+S(X_2)\bigr)+\varepsilon
        \le\gamma S(X)+\varepsilon,
 \end{aligned}
\]
contrary to equality in \eqref{eq:bound}.

Thus the connected set $T\setminus X$ lies in a single face $F$.
Every mark lies on its boundary. If a mark lies inside an edge, the
face on at least one side of the edge is $F$. This face is constant
along that side of the open edge, since each compact subsegment has
a thin strip on that side disjoint from the graph. Both endpoints
therefore lie on the boundary. This accounts for every vertex by
Lemma~\ref{lem:max}.

The boundary walk of $F$ has length at least $N$ in edges. Every
other face has boundary length at least three. Indeed, $H$ is simple,
and a bridge is counted twice. A walk bounding a face in just two
steps would have to traverse a bridge in both directions with both
ends of degree one, impossible since $H$ is connected and $N\ge3$.
Euler's formula gives $h-N+1$ other faces, hence
$2h\ge N+3(h-N+1)$, proving \eqref{eq:upper}.
\end{proof}

\section{A common minimum spanning tree for both signs}\label{sec:motion}

Let $c$ be the number of distinct lengths of the $h$ edges of $H$.
We shall prove the complementary bound
\begin{equation}\label{eq:lower}
 h\ge 2N-4+c.
\end{equation}
The minimum spanning tree used in the proof will be chosen \emph{after}
the velocities are specified. To see why, translate the top side of a
unit square horizontally by $t$, keeping the bottom side fixed. All
four side lengths have derivative zero at $t=0$. Yet the two sloping
sides now have length $\sqrt{1+t^2}$. A tree consisting of these two
sides and one horizontal side ceases to be minimal for every
nonzero $t$.

Move each $p\in P$ to $p(t)=p+tv_p$, keeping $p_1=0$ fixed.
Write $P_t$ for the resulting set. Marks at vertices move with them.
If there is an interior mark $x$
on $pq$, give it a velocity $v_x$ and impose
\begin{equation}\label{eq:parallel}
 v_q-v_p\ \parallel\ q-p,\qquad v_x-v_p\ \parallel\ q-p .
\end{equation}
The mark then stays between the endpoints for small $|t|$, and both
link weights are affine functions of $t$. The two extra coordinates
of $v_x$ offset the two scalar conditions in \eqref{eq:parallel}.
We have at least $2N-2$ dimensions left.

Require that the mark velocities extend to a motion preserving the
edge directions of $T$. This costs at most one linear condition by
Lemma~\ref{lem:leaves}. Write $\ell_f(t)$ for the length at time $t$
of an edge $f=ij$ and put $w_f=v_j-v_i$. For each length $d$
occurring in $H$, impose the same derivative on all edges $f\in H$
of that length,
\[
 \ell_f'(0)=\frac{\ip{j-i}{w_f}}{d}=\lambda_d,
 \qquad \lambda_1=0 .
\]
Here $i,j$ denote points of $P$. The equalities within length classes
cost $h-c$ conditions, and fixing the derivative in the last class
costs one more.

\begin{lemma}\label{lem:both}
For every choice of velocities satisfying these conditions, there is
a spanning tree $A$ on the vertex labels which is minimal for $P_t$
for all sufficiently small $|t|$, including zero. It has an edge $e$
with $\ell_e(t)=D(P_t)$ throughout this interval. The moving marks
belong to $H(P_t)$.
\end{lemma}

\begin{proof}
Every edge outside $H$ has a path of strictly shorter edges between
its ends. All these strict inequalities persist for small $|t|$, so
every minimum spanning tree of $P_t$ uses only edges of $H$.
For $f\in H$ of length $d$ we have the exact identity
\begin{equation}\label{eq:square}
 \ell_f(t)^2=d^2+2td\lambda_d+t^2|w_f|^2.
\end{equation}
Order the edges of $H$ first by $d$ and then by $|w_f|^2$, breaking
the remaining ties arbitrarily. Unequal lengths retain their order,
and \eqref{eq:square} orders the ties the same way for either sign of
$t$. Kruskal's algorithm on $H$ in this fixed order gives a tree
$A$ which is also minimal in the complete graph, since $H$ contains
a minimum spanning tree at each of these times. Its last accepted
edge $e$ is longest in $A$, so $\ell_e(t)=D(P_t)$.

It remains to treat a mark inside $pq$, since $A$ need not contain
$pq$. Let $a=|p-q|$. At time zero let $U$ be the component of $p$
formed by edges of length strictly less than $a$. Then $q\notin U$.
Every edge crossing this cut has length at least $a$, and every
crossing edge of length $a$ is eligible, by the cut criterion. For
each such edge, projection onto its original direction bounds its
new length below by $a+t\lambda_a$. For $pq$ this is the exact
length by \eqref{eq:parallel}. The strictly longer crossing edges
stay longer than $pq$. Hence $pq$ remains a shortest edge across
the same cut, so the mark still lies on $H(P_t)$.
\end{proof}

\begin{proposition}\label{prop:rigid}
Every velocity of a vertex of $P$ or a mark in the above motion
vanishes. In particular \eqref{eq:lower} holds.
\end{proposition}

\begin{proof}
Choose $A,e$ by Lemma~\ref{lem:both}. At time zero we may replace
$K$ by $A$ when computing $W(K+B_X)$. Indeed the components of $K$
and $A$ agree at every level, and they still agree after adding the
same links. By \eqref{eq:levels}, a minimum spanning tree of $A+B_X$
is therefore minimal in $K+B_X$ at time zero. Write it as
\[
 A'=(A\setminus R)\cup C,\qquad R\subseteq A,\quad C\subseteq B_X .
\]
By Lemma~\ref{lem:max} the links alone connect all vertices at some
level strictly below one. Thus $A'$ contains no edge of weight one.
In particular $e\in R$.

As the vertices move, $A'$ remains a spanning tree. We use only
that its weight bounds from above the minimum subtracted in $G$.
The link weights $\beta_b(t)$ for $b\in C$ are affine. Subtracting
the weight of $A'$ from that of $A$ and using \eqref{eq:bound} gives
\begin{equation}\label{eq:compare}
 \begin{aligned}
 \gamma L(t)&\ge\gamma S(X_t)\ge G_{P_t}(X_t)-\varepsilon D(P_t)\\
 &\ge (1-\varepsilon)\ell_e(t)
    +\sum_{f\in R\setminus\{e\}}\ell_f(t)-\sum_{b\in C}\beta_b(t)
    =: B(t).
 \end{aligned}
\end{equation}
At zero all inequalities are equalities.

For a function $u$ put $\Delta_t u=u(t)+u(-t)-2u(0)$.
Each $\ell_f$ is convex as the norm of an affine function.
Since $L$ is affine and $1-\varepsilon>0$, we get
\[
 0=\gamma\Delta_t L\ge\Delta_t B
   \ge (1-\varepsilon)\Delta_t\ell_e
   =2(1-\varepsilon)\bigl(\sqrt{1+t^2|w_e|^2}-1\bigr)\ge0
\]
by \eqref{eq:square} and $\lambda_1=0$. It follows that $w_e=0$,
so $D(P_t)=1$ throughout the interval. Also the two nonnegative
gaps $\gamma L(\pm t)-B(\pm t)$ sum to zero. Thus all inequalities
in \eqref{eq:compare} are equalities for both signs.

We again have maximizers of \eqref{eq:max} with $p_1=0$. By our
choice of $Q$,
\[
 0\ge\Delta_t Q
 =2t^2\left(\sum_{p\in P}|v_p|^2+\sum_{x\in X}|v_x|^2\right).
\]
All velocities vanish. Thus at most $1+(h-c)+1$ homogeneous linear
equations reduce a space of dimension at least $2N-2$ to zero.
This proves \eqref{eq:lower}.
\end{proof}

Combining \eqref{eq:upper} and \eqref{eq:lower} yields
\[
 2N-4+c\le h\le2N-3.
\]
Since $c\ge1$, we have $c=1$ and $h=2N-3$.

\section{The triangular lattice}\label{sec:grid}

Equality in the face count in Proposition~\ref{prop:face} means that
the boundary walk of $F$ visits each vertex exactly once and all other
faces have boundary length three. Since $c=1$ and $D(P)=1$, every
edge of $H$ has length one. At each vertex exactly one sector between
consecutive edges belongs to $F$. Each other sector has angle
$60^\circ$ or, for the exterior of an equilateral triangle,
$300^\circ$. The remaining angle is also a multiple of $60^\circ$.
By connectedness, all edges are unit steps in the triangular lattice
generated by one directed edge and its rotation through $60^\circ$,
with origin at one endpoint. This argument also covers a bounded
common face $F$.

\begin{lemma}\label{lem:grid}
Let $P$ lie in a unit triangular lattice and be connected by unit
steps in $P$. Then $S(X)\ge\sigma G_P(X)$ for every nonempty finite
set of marks $X$ on $H(P)$.
\end{lemma}

\begin{proof}
The singleton case is immediate. In a unit basis at angle $60^\circ$
the squared length of a lattice vector is $r^2+rs+s^2$ for integers
$r,s$. Its least positive value is one, attained just by the six
elementary steps, as follows from $(2r+s)^2+3s^2=4$. Thus in the
nonsingleton case $D(P)=1$ and all eligible edges are elementary
steps. For each lattice vertex $i$ let $f_i$ be the continuous
function affine on each elementary triangle which takes value one
at $i$ and zero at all other lattice vertices. On any one
triangle the three barycentric coordinates are the only possibly
nonzero functions. They are nonnegative, sum to one and have gradient
norm $1/\sigma$, the reciprocal of the altitude.

For three real numbers with sum zero, half the sum of their absolute
values equals the largest absolute value. Apply this to the changes
in the three coordinates on a segment in one triangle. Subdividing
an arbitrary segment at triangle boundaries gives
\begin{equation}\label{eq:bary}
 \frac12\sum_i |f_i(z')-f_i(z)|\le\frac{|z'-z|}{\sigma}.
\end{equation}
The coordinates agree on common sides, and a bounded segment meets
only finitely many triangles.

Put $b_i=\max_{x\in X} f_i(x)$. Below level one all vertices of $K$
are isolated. A mark $x$ gives a link to $i$ exactly when $f_i(x)>0$.
Its weight is $1-f_i(x)$ by linear interpolation along a unit edge.
Thus vertex $i\in P$ is reached for a set of levels in $[0,1)$ of
length $b_i$. For $i\notin P$ we have $b_i=0$. From level one on
$n_X(t)=1$, so \eqref{eq:gain} gives
\begin{equation}\label{eq:maxima}
 G_P(X)=\sum_i b_i-1 .
\end{equation}

Root a shortest tree for $X$ at one mark and visit each vertex after
its parent. Let $a_i$ be the current maximum of $f_i$ over the
vertices visited. Initially $\sum_i a_i=1$. Adding a child $z'$ of
$z$ increases this sum by
\[
 \begin{aligned}
 \sum_i (f_i(z')-a_i)_+
 &\le \sum_i (f_i(z')-f_i(z))_+\\
 &=\tfrac12\sum_i|f_i(z')-f_i(z)|\le |z'-z|/\sigma
 \end{aligned}
\]
by \eqref{eq:bary}, where $r_+=\max(r,0)$. At the end $a_i\ge b_i$
for each $i$, and each edge has been counted once. This gives
$\sum_i b_i\le1+S(X)/\sigma$, as required by \eqref{eq:maxima}.
\end{proof}

\begin{proof}[Proof of Theorems~\ref{thm:marked} and~\ref{thm:main}]
The extremal counterexample satisfies the hypotheses of
Lemma~\ref{lem:grid}, a contradiction. This proves the marked
inequality. Setting $X=P$ gives $S(P)\ge\sigma M(P)$. For the unit
equilateral triangle this gives $S(P)\ge\sqrt{3}$, with equality
by the three segments to the center.
\end{proof}

\section{Connected sets and the formal proofs}\label{sec:formal}

\begin{corollary}\label{cor:length}
For every finite set $P\subset\R^2$ with $|P|\ge2$,
\[
 \inf\{\HH^1(E): P\subseteq E\subseteq\R^2,\ E\text{ connected}\}
 = S(P)\ge\sigma M(P),
\]
where $\HH^1$ is one-dimensional Hausdorff outer measure, normalized
by sums of diameters.
\end{corollary}

\begin{proof}
Subdividing the edges of a shortest tree into arbitrarily short
segments shows that its image has $\HH^1$ at most $S(P)$. Conversely,
let $E$ be connected, contain $P$ and have finite $\HH^1$.
Given $\eta>0$, cover $E$ by countably many open sets of diameter
less than $\eta$ with sum of diameters at most $\HH^1(E)+\eta$.
Indeed, take a cover with diameters less than $\eta/2$ and error
less than $\eta/2$, then enlarge the sets by open neighborhoods
whose radii sum to less than $\eta/4$.

Discard sets missing $E$ and join two sets when they meet on $E$.
The resulting graph is connected, since a separation would give a
separation of $E$ by relatively open sets. Assign each point of $P$
to a set containing it. Join the assigned sets by finitely many paths
and take a tree, pruning leaves with no assigned point. For each tree
edge choose a point of $E$ in the corresponding intersection.

At a set $V$ of degree $d_V$ with $k_V$ assigned points, join these
points and the $d_V$ chosen points to one of them by straight segments.
Adjacent stars share a chosen point, so their union connects $P$.
Since $d_V+k_V\ge2$ even for a one-vertex tree, and
$\sum_V(d_V+k_V-2)=|P|-2$, it follows that
\[
 S(P)\le\sum_V(d_V+k_V-1)\diam V
 \le \HH^1(E)+\eta+(|P|-2)\eta .
\]
Let $\eta$ tend to zero and apply Theorem~\ref{thm:main}.
\end{proof}

\subsection*{Formalization in Lean}
The ancillary files contain two versions of the same proof.
The passage to Hausdorff measure in Corollary~\ref{cor:length} is
proved here only.

In \texttt{lean-proofs.zip} (Lean~4.19.0), the file
\texttt{GP/Main.lean} proves Theorem~\ref{thm:marked}
as \texttt{GP.markedGP} and deduces the inequality of
Theorem~\ref{thm:main} as \texttt{GP.gilbert\_pollak}.
The theorem \texttt{GP.ratio\_minimum} in \texttt{GP/Sharp.lean}
proves that $\sqrt{3}/2$ is the minimum ratio.
The file \texttt{GP/Network.lean} uses finite networks as in
\cite[Section~7]{tomar}. Passing to a spanning tree of the component
containing the terminals does not increase length. The definition
of a mark in \texttt{GP/Marked.lean} allows the redundant endpoint
links discussed in Section~\ref{sec:maximum}.

The formal proof of \eqref{eq:upper} uses linear functionals on the
space of circulations in place of Euler's formula. The files
\path{GP/CommonTree.lean} and \path{GP/CarrierMotion.lean} cover the
choice of a common tree and the persistence of the marked edge,
respectively. The proof of the lower bound in \eqref{eq:compare} is
in \path{GP/Comparison.lean}.

The file \texttt{lean-atlas.zip} contains a port to Lean~4.36.0.
It imports the original
\href{https://github.com/facebookresearch/atlas-lean/blob/0593a9fa66db90962fc0bd182e294bbd88eaed47/MathlibExt/Geometry/SteinerRatio.lean\#L137-L153}{ATLAS formulation}
of the conjecture without changing its definitions.
In \texttt{GPA/Compare.lean} we identify the two network lengths
with the corresponding ATLAS infima over trees for each nonempty
finite set. The theorem \texttt{gilbertPollakFromMinimum} in
\texttt{GilbertPollakAtlas.lean} proves the ATLAS statement using
both the lower bound and the equilateral example proved here.

The ancillary file \texttt{README.txt} gives verification instructions.
These proofs use only \texttt{propext},
\texttt{Classical.choice} and \texttt{Quot.sound}.


\begin{thebibliography}{9}
\raggedright

\bibitem{thesis}
P. O. de Wet, \emph{Geometric Steiner minimal trees},
Ph.D. thesis, University of South Africa, Pretoria, 2008.
\href{https://hdl.handle.net/10500/1981}{hdl:10500/1981}.

\bibitem{lattice}
P. O. de Wet, \emph{The Steiner ratio for points on a triangular
lattice}, ORiON \textbf{24} (2008), 185--193.
\href{https://doi.org/10.5784/24-2-66}{doi:10.5784/24-2-66}.

\bibitem{dh}
D.-Z. Du and F. K. Hwang, \emph{A proof of the Gilbert--Pollak
conjecture on the Steiner ratio}, Algorithmica \textbf{7} (1992),
121--135.
\href{https://doi.org/10.1007/BF01758755}{doi:10.1007/BF01758755}.

\bibitem{gp}
E. N. Gilbert and H. O. Pollak, \emph{Steiner minimal trees},
SIAM J. Appl. Math. \textbf{16} (1968), 1--29.
\href{https://doi.org/10.1137/0116001}{doi:10.1137/0116001}.

\bibitem{formal}
\emph{The Gilbert--Pollak Inequality: A Proof and Formal Verification},
version 1.0.0, 2026.
\href{https://github.com/cxd000369-a11y/gilbert-pollak-formal-proof/tree/8f3a60e1f8593230953048a79756d80ef225b814}{GitHub, revision~\texttt{8f3a60e}}.

\bibitem{he}
J. He, \emph{An Ultrametric Approach to the Gilbert--Pollak
Conjecture}, preprint, 2026.
\href{https://github.com/jeffreyhe2048/gilbert-pollak-conjecture/releases/tag/v1-2026-12-13}{GitHub, version~1}.

\bibitem{it}
A. O. Ivanov and A. A. Tuzhilin, \emph{The Steiner ratio
Gilbert--Pollak conjecture is still open. Clarification statement},
Algorithmica \textbf{62} (2012), 630--632.
\href{https://doi.org/10.1007/s00453-011-9508-3}{doi:10.1007/s00453-011-9508-3}.

\bibitem{ke}
Y. Ke, T. Huang, Y. Shu, D. He, J. Gai and L. Wang,
\emph{Towards solving the Gilbert--Pollak conjecture via large
language models}, Proc. 43rd International Conference on Machine
Learning, Proc. Mach. Learn. Res. \textbf{306} (2026), 56442--56498.
\href{https://proceedings.mlr.press/v306/ke26a.html}{PMLR}.

\bibitem{tomar}
T. S. Tomar, \emph{The Steiner ratio is at least $0.8564$},
preprint, 2026.
\href{https://hexagonmath.org/2611.00379v2}{Hexagon 2611.00379v2}.

\end{thebibliography}
\end{document}